\documentclass[12pt]{amsart}
\usepackage{amsmath,amsfonts,amsthm}
\usepackage{amssymb,latexsym}
\usepackage{rotating}
\usepackage[colorlinks=true, linkcolor=blue, citecolor=red]{hyperref}
\usepackage{graphicx}
\usepackage[all]{xy}
\usepackage{layout} 

\usepackage{microtype}
\theoremstyle{plain}
\newtheorem{theorem}{Theorem}[section]
\newtheorem{lemma}[theorem]{Lemma}

\newtheorem{corollary}[theorem]{Corollary}

\theoremstyle{definition}

\newtheorem{definition}[theorem]{Definition}

\newtheorem*{proofb}{Proof of Theorem~\ref{thm_main}}
\newtheorem*{proofc}{Proof of Theorem~\ref{thm_dim_k0_iso}}
\newtheorem*{proofd}{Proof of Theorem~\ref{thm_k0_dim_iso}}
\newtheorem*{proofe}{Proof of Corollary~\ref{cor_mu_system}}

\numberwithin{equation}{section}

\def\-{\raisebox{0.75pt}{\textbf{-}}}

\newcommand{\Hom}{\mathrm{Hom}}

\title{
Elliott's abstract classifying category
}

\author{George A. Elliott, Nasser Golestani, and Saeid Maleki Ouche}

\address[\textbf{George A. Elliott}]{Department of Mathematics\\ University of Toronto\\ Toronto, Ontario, Canada\ \ M5S 2E4}
\email {elliott@math.toronto.edu}

\address[\textbf{Nasser Golestani}]{Department of Pure Mathematics, Faculty of Mathematical Sciences,
 Tarbiat Modares University, 
 Tehran\\ Iran}
\email{n.golestani@modares.ac.ir}

\address[\textbf{Saeid Maleki Ouche}]{Department of Pure Mathematics, Faculty of Mathematical Sciences,
 Tarbiat Modares University,
 Tehran\\ Iran}
\email{saeidmalekiouche@modares.ac.ir}

\subjclass[2010]{46L35, 46M15}
\keywords{Classification, Classification functor, Classifying category, Cuntz semigroup, Elliott invariant, Separable C*-algebra}

\begin{document}

\maketitle


\begin{abstract}
In 2010, the first author introduced a categorical approach to the
classification of separable C*-algebras,  
formulated in terms of an abstract classifying category 
$\overline{\mathbf{C}^{\mathrm{out}}}$ and 
a classification functor 
$\overline{\mathcal{F}} : \mathbf{C} \to 
\overline{\mathbf{C}^{\mathrm{out} }}$, 
where $\mathbf{C}$ is a category with 
a notion of inner automorphism and 
a complete metric on each hom-set with certain natural properties. 
We show that the Elliott classifying category is universal
among classifying categories, in the sense that 
any classification functor $\mathcal{G} : \mathbf{C} \to \mathbf{D}$ (indeed, any functor), 
respecting approximate inner equivalence of morphisms, uniquely factors through 
$\overline{\mathbf{C}^{\mathrm{out}}}$.
In particular, this is true for the $\mathrm{K}$-theory functor 
with domain consisting of the class of
\( \mathcal{Z} \)-stable, separable, simple, amenable C*-algebras 
satisfying the UCT (a classification functor).
We consider the question of concretely describing 
the universal classification functor for this class of C*-algebras.
\end{abstract}

\section{Introduction}\label{sec_intro}

In 1990, Elliott conjectured that the class of 
simple separable amenable C*-algebras could be classified 
by K-theoretic invariants \cite{el94}. The largest class up to now for which this has been achieved is the class of simple, separable, amenable, $\mathcal{Z}$-stable (equivalently, with finite nuclear dimension) C*-algebras satisfying the UCT \cite{kp00, ph00, egln25, tww17, gl20, gl22, gl24}. Some results of a preliminary nature have also been obtained concerning a class of non-$\mathcal{Z}$-stable algebras \cite{eln24, en23}.

\medskip

In 2010, Elliott introduced a categorical approach to 
the classification of certain ``separable'' objects using 
the notion of a classification functor \cite{el10}. In \cite{el10}, a functor $F$ from a category $\mathbf{C}$ to another category $\mathbf{D}$ is called a classification functor if $F(a) \cong F(b)$
implies $a \cong b$, for $a, b \in \mathbf{C}$, and a strong classification functor if each isomorphism
$F(a) \to F(b)$ is the image of an isomorphism $a \to b$. This approach was used
to express the classification of AF~algebras in terms of the category of 
Bratteli diagrams defined in \cite{aeg15}, and the classification of
Cantor minimal systems by means of the category of ordered Bratteli diagrams defined in \cite{aeg21, go23}. 

\medskip

In this paper, we point out that, in the setting of \cite{el10}, any functor 
respecting approximate inner equivalence of morphisms 
factors uniquely through the Elliott abstract classification functor 
(see the abstract and Theorem~\ref{thm_main} for the precise formulation). 
For instance, this is true for 
the $\mathrm{K}$-theory functor defined on the category \( \mathbf{S} \) 
of separable C*-algebras 
(Section~\ref{sec_main}). 
Thus, the abstract classifying category of \cite{el10} is the \emph{universal}
such category, and in particular, the universal classifying category with this property. 

For certain subcategories of the category \( \mathbf{S} \) (for instance,
the classification of AF~algebras by $\mathrm{K}$-theory or 
by Bratteli diagrams) there has been established an equivalence 
of categories between the universal abstract classifying category 
and a familiar concrete one. 
This suggests that concrete C*-algebra classification approaches are 
always just realizations of Elliott's abstract approach, 
and can be summarized as homomorphism theorems (with uniqueness),
which happen to yield isomorphism theorems (with much simpler invariants 
but without uniqueness in general).
This is perhaps due to the fact
that almost all approaches to classifying 
C*-algebras use the Elliott intertwining argument,
which is at the heart of the abstract classification approach.

Our remarks perhaps suggest looking for concrete realizations for this
abstract approach to the classification of categories for the cases of
countable groups (even just finite simple groups!), countably generated algebras, and
pointed von~Neumann algebras with separable predual,
which are mentioned as examples in \cite[Section~4]{el10}.

\pagestyle{plain} 

\section{The Main Result}\label{sec_main}

We recall some notions from \cite{el10} for the convenience of the reader. 
Let $\mathbf{C}$ be a category satisfying the hypotheses of \cite[Theorem~1]{el10}; 
that is, there is a notion of inner automorphism in \( \mathbf{C} \), 
satisfying the axiom that the composition of an arbitrary morphism with 
an inner automorphism, on the domain side, is equal to the composition of 
the same morphism with another inner automorphism on the codomain side. 
It follows that the category $\mathbf{C}^{\mathrm{out}}$, 
the objects of which are the same as those of $\mathbf{C}$, and 
the morphisms of which are those of $\mathbf{C}$ considered modulo inner automorphisms, 
is a classifying category for $\mathbf{C}$. 

\medskip

Suppose that for each pair of objects of $\mathbf{C}$ 
the set of morphisms between these objects is endowed with 
a complete metric space structure, and that continuity and isometry 
with regard to composition of morphisms hold as follows. 

\medskip

First, for any three objects, 
composition of morphisms from the first object to the second with 
morphisms from the second object to the third is a (jointly) continuous map 
into the space of morphisms from the first object to the third. 

\medskip

Second, for any two objects, and for a fixed inner automorphism of the second object, 
composition with this (on the codomain side) is 
an isometry from the space of all morphisms from the first object to the second object onto itself. (In particular, the relation between two morphisms that one is the limit of the other composed with inner automorphisms is transitive and symmetric---an equivalence relation.)

\medskip

It follows by \cite[Theorem~3]{el10} that the quotient category $\overline{\mathbf{C}^{\mathrm{out}}}$, the objects of which
are the same as those of $\mathbf{C}$, and the morphisms of
which are the closures of the equivalence classes of morphisms of $\mathbf{C}$ modulo inner automorphisms, 
and for which the product of two morphisms is defined as the closure of the product of the corresponding two closed sets of morphisms of $\mathbf{C}$ (this is indeed a category), is a classifying category, and the correspondence
\[ \overline{\mathcal{F}} : \mathbf{C} \to \overline{\mathbf{C}^{\mathrm{out}}}, \ \overline{\mathcal{F}}(A) = A, \ \overline{\mathcal{F}}(\varphi) = [\varphi], \]
where \( [\varphi] \) denotes the closure of the equivalence class of \( \varphi \) (cf.~above), is a strong classification functor. 

\begin{definition}\label{def_au_catc}
Let $\mathbf{C}$ be a category such that the categories 
$\mathbf{C}^{\mathrm{out}}$ and $\overline{\mathbf{C}^{\mathrm{out}}}$ 
can be defined as above. Let $A, B \in \mathbf{C}$ and 
$\varphi, \psi \in \Hom(A, B)$. 
We shall say that $\varphi$ and $\psi$ are
\emph{approximately inner (a.i.) equivalent}, 
denoted by $\varphi \approx_{a.i.} \psi$, if 
there is a sequence $(\theta_n)_{n = 1}^{\infty}$ 
in the group of inner automorphisms $\mathrm{Inn}(B)$ such that 
$d(\theta_n \circ \varphi, \psi) \xrightarrow{n \to \infty} 0$ 
where $d$ is the complete metric on 
the set of morphisms \( \Hom(A, B) \) 
as postulated at the beginning of this section. 
(Recall that this relation is an equivalence relation.)
\end{definition}

\begin{lemma}\label{lem_au_fbar}
Let $A, B \in \mathbf{C}$ and 
$\varphi, \psi \in \Hom(A, B)$. Then 
$\varphi \approx_{a.i.} \psi$ if and only if 
$\overline{\mathcal{F}}(\varphi) = \overline{\mathcal{F}}(\psi)$.
\end{lemma}

\begin{proof}
Suppose that $\varphi \approx_{a.i.} \psi$ and let $(\theta_{n})_{n=1}^{\infty}$ be a sequence in $\mathrm{Inn}(B)$ implementing the approximately inner equivalence. Then 
$\psi \in [\varphi]$, since
$d(\theta_n \circ \varphi, \psi) \xrightarrow{n \to \infty} 0$. Also for every $\theta \in \mathrm{Inn}(B)$, we have 
$d(\theta \circ \theta_{n} \circ \varphi, \theta \circ \psi) \to 0$ 
and hence 
$\mathcal{F}(\psi) \subseteq \overline{\mathcal{F}}(\varphi)$, and so $\overline{\mathcal{F}}(\psi) = \overline{\mathcal{F}(\psi)} \subseteq \overline{\mathcal{F}}(\varphi)$. Similarly, 
$\psi \approx_{a.i.} \varphi$ implies $\overline{\mathcal{F}}(\varphi) \subseteq \overline{\mathcal{F}}(\psi)$. Thus, $\overline{\mathcal{F}}(\varphi) = \overline{\mathcal{F}}(\psi)$. 

For the converse, let
$\overline{\mathcal{F}}(\varphi)=\overline{\mathcal{F}}(\psi)$.
Since 
$\psi \in [\varphi]$, there is a sequence
$(\varphi_{n})_{n=1}^{\infty}$ of morphisms inner equivalent to \( \varphi \) 
such that 
$d(\varphi_n, \psi) \xrightarrow{n \to \infty} 0$. Thus, 
for any $n \geq 1$, there is $\theta_{n} \in \mathrm{Inn}(B)$ 
such that $\varphi_{n} = \theta_{n} \circ \varphi$, 
and 
$d(\theta_n \circ \varphi, \psi) \xrightarrow{n \to \infty} 0$; 
that is, $\varphi \approx_{a.i.} \psi$. 
\end{proof}

The following statement is the main result of this paper.

\begin{theorem}\label{thm_main}
Let $\mathbf{C}$ be a category with a notion of inner automorphism
 as in the beginning of this section.
Let $\mathbf{D}$ be an arbitrary category and 
$\mathcal{G} : \mathbf{C} \to \mathbf{D}$ be a functor  
with the following property: for any
$A, B \in \mathbf{C}$ and any
$\varphi, \psi \in \Hom(A, B)$, 
$\mathcal{G}(\varphi) = \mathcal{G}(\psi)$ 
whenever $\varphi \approx_{a.i.} \psi$. Then there is 
a unique functor 
$\overline{\mathcal{G}} :\overline{\mathbf{C}^{\mathrm{out}}} \to \mathbf{D}$ 
such that 
$\mathcal{G} = \overline{\mathcal{G}} \ \overline{\mathcal{F}}$, 
i.e., the following diagram commutes:
\[\xymatrix{
\mathbf{C} \ar[rr]^{\overline{\mathcal{F}}} \ar[rd]_{\mathcal{G}}
&& \overline{\mathbf{C}^{\mathrm{out}}} \ar[dl]^{\overline{\mathcal{G}}}
\\
& \mathbf{D}.
}\]
Moreover:
\begin{enumerate}
\item\label{thm_main_it1}
$\mathcal{G}$ is a full functor if, and only if, $\overline{\mathcal{G}}$ is full.

\item\label{thm_main_it2}
If 
$\mathcal{G}(\varphi) = \mathcal{G}(\psi)$ implies 
$\varphi \approx_{a.i.} \psi$ for all $\varphi, \psi \in \Hom(A, B)$ and all $A, B \in \mathbf{C}$, then 
$\overline{\mathcal{G}}$ is faithful. (In particular, if $\mathcal{G}$ is a faithful functor then so also is
$\overline{\mathcal{G}}$.)

\item\label{thm_main_it3}
$\mathcal{G}$ is a (strong) classification functor if, and only if, 
so also is $\overline{\mathcal{G}}$.

\item\label{thm_main_it4}
If $\mathcal{G}$ satisfies the assumption of \eqref{thm_main_it2}
and is full and essentially surjective, then
$\overline{\mathcal{G}}$ is an equivalence of categories. 
\end{enumerate}
\end{theorem}

\begin{proof}
We define the functor
$\overline{\mathcal{G}} :\overline{\mathbf{C}^{\mathrm{out}}} \to \mathbf{D}$
by
 \[ \overline{\mathcal{G}}(A) = \mathcal{G}(A)\ \ \text{and} \ \ \overline{\mathcal{G}}([\varphi]) = \mathcal{G}(\varphi), \]
for all $A, B \in \mathbf{C}$ and all 
$\varphi \in \Hom(A, B)$.
The functor $\overline{\mathcal{G}}$ is well defined. Indeed, 
let $\varphi, \psi \in \Hom(A, B)$ with 
$[\varphi] = [\psi]$, that is, $\varphi \approx_{a.i.} \psi$. Then 
$\mathcal{G}(\varphi) = \mathcal{G}(\psi)$, by assumption. Let $\mathcal{J} : \overline{\mathbf{C}^{\mathrm{out}}} \to \mathbf{D}$ be another functor such that $\mathcal{G} = \mathcal{J} \overline{\mathcal{F}}$. Then for $A \in \mathbf{C}$, $\mathcal{J}(A) = \mathcal{J} \overline{\mathcal{F}}(A) = \mathcal{G}(A) = \overline{\mathcal{G}} \ \overline{\mathcal{F}}(A) = \overline{\mathcal{G}}(A)$. Also, for any $B \in \mathbf{C}$ and any 
$\varphi \in \Hom(A, B)$, $\mathcal{J}([\varphi]) = \mathcal{J} \overline{\mathcal{F}}(\varphi) = \mathcal{G}(\varphi) = \overline{\mathcal{G}} \ \overline{\mathcal{F}}(\varphi) = \overline{\mathcal{G}}([\varphi])$. Hence $\mathcal{J} = \overline{\mathcal{G}}$, proving uniqueness of $\overline{\mathcal{G}}$.

For \eqref{thm_main_it1}, suppose that $\mathcal{G}$ is full and let 
$A, B \in \mathbf{C}$ and choose
$\psi \in \Hom(\overline{\mathcal{G}}(A), \overline{\mathcal{G}}(B))$. 
By definition of $\overline{\mathcal{G}}$, there is 
$\varphi \in \Hom(A, B)$ such that 
$\mathcal{G}(\varphi) = \psi$. Hence 
$\overline{\mathcal{G}}([\varphi]) = \psi$. Conversely, suppose that $\overline{\mathcal{G}}$ is full. As $\overline{\mathcal{F}}$ is full and $\mathcal{G} = \overline{\mathcal{G}} \ \overline{\mathcal{F}}$, $\mathcal{G}$ is full.

For \eqref{thm_main_it2}, let $A, B \in \mathbf{C}$ and 
$\varphi, \psi \in \Hom(A, B)$ be such that
$\overline{\mathcal{G}}([\varphi]) = \overline{\mathcal{G}}([\psi])$. Then
\[ \mathcal{G}(\varphi) = \overline{\mathcal{G}} \ \overline{\mathcal{F}}(\varphi) = \overline{\mathcal{G}}([\varphi]) = \overline{\mathcal{G}}([\psi]) = \overline{\mathcal{G}} \ \overline{\mathcal{F}}(\psi) = \mathcal{G}(\psi). \] 
Thus, by hypothesis, $\varphi \approx_{a.i.} \psi$, and hence $[\varphi] = [\psi]$ by Lemma~\ref{lem_au_fbar}. Therefore, $\overline{\mathcal{G}}$ is faithful.

For \eqref{thm_main_it3}, suppose that $\mathcal{G}$ is a classification functor 
and let $A, B \in \mathbf{C}$ satisfy 
$\overline{\mathcal{G}}(A) \cong \overline{\mathcal{G}}(B)$. 
Since $\overline{\mathcal{F}}(A) = A$ and 
$\overline{\mathcal{F}}(B) = B$, the equation 
$\mathcal{G} = \overline{\mathcal{G}} \ \overline{F}$ 
implies that $\mathcal{G}(A) \cong \mathcal{G}(B)$ and hence 
$A \cong B$, as $\mathcal{G}$ is a classification functor. This shows that $\overline{\mathcal{G}}$ is a classification functor. 

Now 
let $\mathcal{G}$ be a strong classification functor and 
$\overline{\mathcal{G}}(A) \cong \overline{\mathcal{G}}(B)$ 
by an isomorphism 
$\psi \in \Hom(\overline{\mathcal{G}}(A), \overline{\mathcal{G}}(B))$. 
Since $\mathcal{G}(A) \cong \mathcal{G}(B)$ and
$\mathcal{G}$ is a strong classification functor,
we see that
there is an isomorphism 
$\varphi \in \Hom(\mathcal{G}(A), \mathcal{G}(B))$ 
such that $\mathcal{G}(\varphi) = \psi$. Hence, 
$\overline{\mathcal{G}}([\varphi]) = \psi$. This shows that 
$\overline{\mathcal{G}}$ is a strong classification functor. The converse of \eqref{thm_main_it3} follows from the facts that the composition of two (strong) classification functors is again a (strong) classification functor and that $\overline{\mathcal{F}}$ is a strong classification functor.

For \eqref{thm_main_it4}, recall that a functor is 
an equivalence of categories if, and only if, it is 
full, faithful, and essentially surjective 
\cite[Theorem~IV.4.1]{la98}. The functor $\overline{\mathcal{G}}$ is 
full (by \eqref{thm_main_it2}), faithful, and 
essentially surjective (it inherits these properties from $\mathcal{G}$), and 
therefore, $\overline{\mathcal{G}}$ is an equivalence of categories. 
\end{proof}

Denote by $\mathbf{S}$ the category of all separable C*-algebras as objects and 
$*$-homomorphisms as morphisms. As pointed out in \cite{el10}, \( \mathbf{S} \) satisfies the hypotheses of \cite[Theorem~1]{el10} stated in Section~\ref{sec_main} above. Consider the
categories $\mathbf{S}^{\mathrm{out}}$ and $\overline{\mathbf{S}^{\mathrm{out}}}$ corresponding to the categories $\mathbf{C}^{\mathrm{out}}$ and $\overline{\mathbf{C}^{\mathrm{out}}}$ of Section~\ref{sec_main}, with \( \mathbf{C} = \mathbf{S} \), with respect to the usual notion of inner automorphism of $A \in \mathbf{S}$, as a \( * \)-automorphism
$\mathrm{Ad} \, u : A \to A$ where \( u \) is a unitary in the unitization of $A$, and (as in \cite{el10}) the following complete metric on the set of morphisms between two objects. 

For $A \in \mathbf{S}$, choose 
a sequence $(a_n)_{n = 1}^{\infty}$ 
of elements of $A$ such that $\{ a_{1}, a_{2}, \ldots \}$ is dense in 
the closed unit ball of $A$. For $B \in \mathbf{S}$, consider the complete metric on
$\Hom(A, B)$ with the formula
\[ d(\varphi ,\psi) = \sum_{n = 1}^{\infty} \frac{\Vert \varphi(a_n) - \psi(a_n) \Vert}{2^n} \] 
where $\varphi, \psi \in \Hom(A, B)$. As pointed out 
in \cite[Example~4.3]{el10}, the topology 
induced by the metric $d$ on $\Hom(A, B)$ and 
the topology of pointwise convergence coincide. Theorem~\ref{thm_main} takes the following form in this context.

\begin{corollary}\label{cor_main}
Let $\mathbf{C}$ be a subcategory of the
category of separable C*-algebras \( \mathbf{S} \),
with \( \Hom_{\mathbf{C}}(A, B) = \Hom_{\mathbf{S}}(A, B) \) for \( A, B \in \mathbf{C}\), let $\mathbf{D}$ 
be an arbitrary category, and let 
$\mathcal{G} : \mathbf{C} \to \mathbf{D}$ be a functor  
with the following property: for any
$A, B \in \mathbf{C}$ and any
$\varphi, \psi \in \Hom(A, B)$, 
$\mathcal{G}(\varphi) = \mathcal{G}(\psi)$ 
whenever $\varphi \approx_{a.i.} \psi$. Then there is 
a unique functor 
$\overline{\mathcal{G}} :\overline{\mathbf{C}^{\mathrm{out}}} \to \mathbf{D}$ 
such that 
$\mathcal{G} = \overline{\mathcal{G}} \ \overline{\mathcal{F}}$. 
Moreover, the statements \eqref{thm_main_it1}--\eqref{thm_main_it4} of Theorem~\ref{thm_main} hold.
\end{corollary}

\section{C*-algebras: the isomorphism theorem}

Let us review the classification of what might be called 
the \emph{classically classifiable class} of C*-algebras, 
the \( \mathcal{Z} \)-stable (non-zero) separable simple amenable C*-algebras 
satisfying the (possibly redundant) Universal Coefficient Theorem (UCT), 
a subcategory of the category \( \mathbf{S} \) considered above of separable C*-algebras 
with \( * \)-homomorphisms as maps, with respect to what might be called 
the naive K-theoretical invariant, now known to be 
a strong classification functor (see references above). 
Since this functor respects approximate inner equivalence 
(arising from unitaries in the unitization), 
it factors uniquely through the universal such functor 
of Theorem~\ref{thm_main} and Corollary~\ref{cor_main}.

Recall that the K-theoretical classification functor in question 
and its range, the corresponding classifying category, 
can be described very simply as follows. 

The classifying category is perhaps best viewed without 
mentioning either the C*-algebras or the functor, 
except that first for simplicity one should perhaps restrict to 
stable C*-algebras. Namely, in the case of stable C*-algebras, 
the classifying category consists of arbitrary pairs of countable abelian groups, 
the first group paired in an arbitrary (continuous) way with an arbitrary topological lattice cone 
with metrizable compact base (the base not part of the invariant). 
Additional objects to be allowed in the classifying category when non-stable C*-algebras 
are to be considered are, first, those above equipped in addition with 
an arbitrary lower semicontinuous extended positive real-valued affine function 
on the cone, strictly positive except at zero. 
(If the C*-algebra is stable this function will be infinite-valued.) 
To allow for unital algebras one must allow the object to possibly include 
a specific element of the first abelian group, for which the pairing with 
the cone exactly yields the specified lower semicontinuous affine function, 
which is of course now finite-valued and continuous. 
The morphisms in this category, although not necessarily isomorphisms, are the natural ones. 

The (K-theoretical) classification functor is as follows. 
The \( \mathrm{K}_{0} \)-group and Banach algebra \( \mathrm{K}_{1} \)-group 
constitute the two (countable) abelian groups. 
The lattice cone consists of the lower semicontinuous extended positive real-valued traces 
on the positive part of the C*-algebra, finite-valued on the Pedersen ideal. 
The pairing with the \( \mathrm{K}_{0} \)-group is the natural one 
(see Theorem~8 and Corollary~9 of \cite{el22}). 
The lower semicontinuous affine function is the norm of the trace (possibly infinite), 
and the specified particular \( \mathrm{K}_{0} \)-class is mandated 
in the unital case as the class of the unit 
(in this case a trace will of course attain its norm on this element). 

This concrete functor exactly exhausts the category of concrete objects described above, and also the isomorphisms between them---but not, in general, all the homomorphisms (see Section~\ref{sec_hom}). To summarize:

\begin{theorem}\label{thm_exa1}
Denote by \( \mathbf{C} \) the category of simple, separable, amenable, 
\( \mathcal{Z} \)-stable C*-algebras satisfying the UCT, 
and by \( \mathbf{E} \) and \( \mathbf{F} : \mathbf{C} \to \mathbf{E} \) 
the concrete category and
concrete (\( K \)-theoretical) functor described above 
(and again below).  
The functor \( \mathbf{F} \)
is a strong classification functor, exhausting the objects of \( \mathbf{E} \)
(but not in general the maps that are not isomorphisms), and there is 
a unique functor
\( \overline{\mathbf{F}} : \overline{\mathbf{C}^{\mathrm{out}}} \to \mathbf{E} \)
such that
\( \mathbf{F} = \overline{\mathbf{F}} \ \overline{\mathcal{F}} \).
\end{theorem}

\begin{proof}
Consider first the purely infinite case (Kirchberg algebras). The functor reduces (since zero is the only trace) to just the two countable abelian groups \( \mathrm{K}_{0} \) and Banach algebra \( \mathrm{K}_{1} \), together with the particular \( \mathrm{K}_{0} \)-class of the unit if these is one. By \cite[Theorem~4.2.4]{ph00} (see also \cite{ki, kp00}) this functor is a strong classification functor, and by \cite[Theorem~5.6]{er95} it is essentially surjective---all ordered pairs of countable abelian groups together with possibly a specified element of the first one are realized by algebras in the class (the invariant is exhausted).

Now consider the (stably) finite case, which by \cite[Corollary~6.8]{fll22} is all that remains (among \( \mathcal{Z} \)-stable simple C*-algebras). Recall that by \cite[Theorem~A]{cetww21}, any simple, separable, amenable, \( \mathcal{Z} \)-stable C*-algebra has finite nuclear dimension. Hence by \cite[Theorem~14.39]{gl24}, the functor under consideration, \( \mathrm{K}_{*} \) together with the \( \mathrm{K}_{0} \)-class of a unit if present, combined with the topological cone of positive tracial linear functionals on the Pedersen ideal, with the topology of pointwise convergence, in duality with the \( \mathrm{K}_{0} \)-group, and the function on traces consisting of the norm (including infinity), is a strong classification functor.

We have simplified slightly the description of the invariant formulated 
in \cite[Theorem~14.39]{gl24}, as in fact, in the present setting 
(in both the finite and infinite cases), the order structure on 
the \( \mathrm{K}_{0} \)-group (a usual ordered group structure when 
there are non-zero projections in the stabilized algebra, 
nothing non-zero in the positive cone in the stably projectionless case, 
and (by \cite[Theorem~1.4 and Proposition~1.5]{cu81}) 
everything positive in the infinite case) is determined 
by the pairing with the tracial cone, 
a non-zero \( \mathrm{K}_{0} \)-element being positive 
in the usual sense, i.e., the class of a projection in the stabilization, 
exactly when it is strictly positive on every non-zero trace. 
(The case with projections being \cite[Theorem~1(a)]{gjs00}, 
and the stably projectionless case being \cite[Corollary~A.8]{egln20}.) 
(The subset of \( \mathrm{K}_{0} \) referred to in \cite{gl24} 
as the distinguished subset of positive elements is just defined by the pairing, 
being the elements on which the trace is strictly less than its norm, 
except in the unital case when the class of the unit is just added to this set.) 
(Interestingly, in the finite case the presence of a unit can be detected 
by the existence of a projection in the algebra 
on which every trace is equal to its norm---such a projection 
is necessarily a unit for the algebra, and in particular is unique. 
This is easily seen using simplicity by 
subtracting the projection from the unit of the bidual of the algebra.)

Note that in the finite (non-zero) case there is (in the present setting) always a non-zero trace (see the remark following the statement of Corollary~3.11 of \cite{bk04}; see also \cite[Corollary~5.1]{ro12}), and so the values of the invariant in the infinite and finite cases do not overlap. One thus has a strong classification functor for the combined case (the entire class \( \mathbf{C} \) under consideration). 

It was shown in \cite{el96} that every object in the category considered above, of pairs of countable abelian groups together with a topological lattice cone with a compact base, in duality with the first of the two groups, arises from a C*-algebra in the class under consideration (proposed to be called the classically classifiable class). Tensoring with the C*-algebra of compact operators, one may suppose that this algebra is stable (if the one constructed was not already). On this algebra the norm function on traces is of course identically infinite. The corresponding unital algebras are then obtained by cutting down by projections representing non-zero positive \( \mathrm{K}_{0} \)-classes. The non-unital hereditary sub-C*-algebras exhaust the possible norm functions on the tracial cone by \cite[Corollary~6.8]{ers11} (see also \cite[Theorem~5.5]{bpt08}, for algebras with non-zero projections, and for bounded norm functions). (In the case of the algebras in question, which are in particular separable, simple, and amenable, the semigroup \( \mathrm{L}(\mathrm{F}(\mathrm{Cu}(A))) \) of \cite{ers11} is equal (see \cite{bpt08}) to the semigroup of extended positive real-valued lower semicontinuous affine functions, strictly positive except at zero, on the tracial cone---the candidates for a norm function.)
\end{proof}

\section{C*-algebras: the homomorphism theorem}\label{sec_hom}

As soon as one looks at algebras beyond the simplest cases (for instance, AF~algebras), 
for instance as shown in \cite{nt96} (for A\( \mathbb{T} \)~algebras), 
the concrete strong classification functor for the classically classifiable class, 
recalled above, which does determine isomorphism, 
is not equivalent to the universal functor of Theorem~\ref{thm_main} and Corollary~\ref{cor_main}. 
This is because, although the concrete classification functor, 
as it determines isomorphism, of course captures any finer concrete invariants 
that might enter into the universal functor for algebras in the classically classifiable class (see below), 
it does not do so in a functorial way.

There is a reasonable candidate for a concrete classification functor 
for the classically classifiable class, equivalent to the universal one 
(of Corollary~\ref{cor_main})---of course not just that given 
by the Yoneda construction (with objects the sets of arrows with codomain a given abstract object, 
considered as modules in a natural sense over the set of arrows 
in the (small) abstract category (composition of a general arrow with 
a special arrow which it matches head to tail), with morphisms set maps between 
these sets of arrows preserving the module structure). 
Namely, one should modify the invariant described above by replacing C*-algebra \( \mathrm{K}_{1} \) by Hausdorffized algebraic \( \mathrm{K}_{1} \) (of the Pedersen ideal of the algebra if it is not algebraically simple), and adjoining the sequence of all such objects obtained by tensoring the given C*-algebra with the dimension drop algebras \( I_{1}, I_{2}, \ldots \), with the natural interrelationships (in other words, the familiar \( \mathrm{K} \)-theory groups with coefficients, with Bockstein operations, but also the analogous structures for tracial cones and algebraic \( \mathrm{K}_{1} \), with a suitable notion of morphism (called ``totally compatible" in \cite[Definition~3]{gl24} to indicate it preserves the structure arising from the inclusion of the tensor products with the dimension drop algebras in the invariant), obtaining the refined category \( \mathbf{E}^{\prime} \) and functor \( \mathbf{F}^{\prime} : \mathbf{C} \to \mathbf{E}^{\prime} \). While it is not clear exactly what values of the invariant will occur in the present setting (in contrast to the isomorphism setting of Theorem~\ref{thm_exa1}), it is easy to imagine a category of quite general objects of which \( \mathbf{E}^{\prime} \) is a particular subcategory. While perhaps not every imaginable value of the (rather complicated) invariant belongs to \( \mathbf{E}^{\prime} \), i.e. it is realized from an algebra in the class \( \mathbf{C} \) by the functor \( \mathbf{F}^{\prime} \), what might be called the homomorphism theorem, stated in Theorem~\ref{thm_exa2} (avoiding the still open stably projectionless case), does say that every map between two objects in \( \mathbf{E}^{\prime} \), i.e., objects arising by the functor from algebras in \( \mathbf{C} \), preserving the appropriate structure, does arise by the functor (in fact from an essentially unique map between the two algebras). This has now been established except in the stably projectionless case (\cite{gln23, bg24}). It would be interesting to see if it can be extracted from the proof of the isomorphism theorem in the stably projectionless case (see \cite{gl20, gl22, gl24}).

\begin{theorem}\label{thm_exa2}
The restriction of the functor \( \mathbf{F}^{\prime} : \mathbf{C} \to \mathbf{E}^{\prime} \) 
to the subcategory of not stably projectionless C*-algebras in \( \mathbf{C} \) 
is a full functor, i.e., if \( A \) and \( B \) are any two such C*-algebras then 
every morphism from \( \mathbf{F}^{\prime}(A) \) to \( \mathbf{F}^{\prime}(B) \) is 
the image of a \( * \)-homomorphism from \( A \) to \( B \); 
furthermore, this *-homomorphism is unique up to 
approximate inner equivalence---in other words 
the functor \( \mathbf{F}^{\prime} \) on 
this subclass is just the universal classification functor of \cite{el10}.
\end{theorem}

\begin{proof}
Since C*-algebras in the statement are not stably projectionless, it is enough to prove the statement in the unital case. As above, these are only the finite and purely infinite cases. 

Existence and uniqueness of maps between unital \( A \) and \( B \) given maps between \( \mathbf{F}^{\prime}(A) \) and \( \mathbf{F}^{\prime}(B) \), in both admissible cases, i.e., \( A \) and \( B \) both finite, and \( B \) purely infinite with no condition on \( A \), hold by, respectively, \cite[Theorem~5.12]{gln23} and \cite[Theorem~5.5]{gl24} in the first case, and \cite[Theorem~6.17]{bg24} in the second case. 
\end{proof}



\begin{thebibliography}{9}

\bibitem{aeg15}
M. Amini, G. A. Elliott, and N. Golestani, \emph{The category of 
Bratteli diagrams}, Canad. J. Math. \textbf{67} (2015), 990--1023.

\bibitem{aeg21}
M. Amini, G. A. Elliott, and N. Golestani, \emph{The category of 
ordered Bratteli diagrams}, Canad. J. Math. \textbf{73} (2021), 1--28.

\bibitem{bk04}
E. Blanchard and E. Kirchberg, \emph{Non-simple purely infinite C*-algebra: 
the Hausdorff case}, J. Funct. Anal. \textbf{207} (2004), 461--513.

\bibitem{bg24}
B. Bouwen and J. Gabe, \emph{A unified approach for 
classifying simple nuclear C*-algebras}, 
arXiv:2412.15968 [math.OA] 20 Dec. 2024.

\bibitem{bpt08}
N. P. Brown, F. Perera, and A. S. Toms, \emph{The Cuntz semigroup, 
the Elliott conjecture, and dimension functions on C*-algebras}, 
J. reine angew. Math. \textbf{621} (2008), 191--211.

\bibitem{cetww21}
J. Castillejos, S. Evington, A. Tikuisis, S. White, and W. Winter, 
\emph{Nuclear dimension of simple C*-algebras}, Invent. math. 
\textbf{224} (2021), 245–290.

\bibitem{cu81}
J. Cuntz, \emph{\( K \)-Theory for Certain C*-Algebras}, 
Ann. of Math., \textbf{113} (1981), 181--197.

\bibitem{el94} 
G. A. Elliott, \emph{The classification problem for 
amenable $\mathrm{C}^{*}$-algebras}, 
in: Proceedings of the International Congress of 
Mathematicians (Z$\ddot{\mathrm{u}}$rich, 1994), vol. 1, 2, 
Birkh$\ddot{\mathrm{a}}$user, Basel, 1995, pp. 922--932.

\bibitem{el96} 
G. A. Elliott, \emph{An invariant for simple C*-algebras}, 
Canadian Mathematical Society, 1945--1995, Vol. 3, pp. 61--90, 
Canadian Math. Soc., Ottawa, Ontario, 1996.

\bibitem{el10} 
G. A. Elliott, \emph{Towards a theory of classification}, 
Adv. Math. \textbf{223} (2010), 30--48.

\bibitem{el22} 
G. A. Elliott, \emph{\( K \)-theory and traces}, 
C. R. Math. Rep. Acad. Sci. Canada  \textbf{44} (2022), 1–15.

\bibitem{egln20} 
G. A. Elliott, G. Gong, H. Lin, and Z. Niu, \emph{The classification of 
simple separable KK-contractible C*-algebras with finite nuclear dimension},
J. Geom. Phys. \textbf{158} (2020), article no. 103861, 51 pp.

\bibitem{egln25} 
G. A. Elliott, G. Gong, H. Lin, and Z. Niu, \emph{On 
the classification of simple amenable C*-algebras with 
finite decomposition rank, II}, J. Noncommut. Geom. 
\textbf{19} (2025), 73--104.

\bibitem{eln24} 
G. A. Elliott, C. G. Li, and Z. Niu, \emph{Remarks on 
Villadsen algebras}, J. Funct. Anal. \textbf{287} (2024), 
article no. 110547, 55 pp.

\bibitem{en23} 
G. A. Elliott and Z. Niu, \emph{Remarks on Villadsen algebras, 
II: a generalized construction and the comparison ratio function.}
arXiv:2209.10649v4 [math.OA] 10 Apr 2023.

\bibitem{ers11}
G. A. Elliott, L. Robert, and L. Santiago, \emph{The cone of 
lower semicontinuous traces on a C*-algebra}, Amer. J. Math. 
\textbf{133} (2011), 969--1005.

\bibitem{er95} 
G. A. Elliott and M. R{\o}rdam, \emph{Classification of 
certain infinite simple C*-algebras}, II, Comment. Math. Helv. 
\textbf{70} (1995), 615--638.


\bibitem{fll22}
X. Fu, K. Li, and H. Lin, \emph{Tracial approximate divisibility and stable rank one},
J. Lond. Math. Soc. \textbf{106} (2022), 3008–3042.

\bibitem{go23}
N. Golestani, \emph{Categorical Relation between 
Dimension Groups, C*-algebras, and 
Cantor Minimal Systems} (Persian), 
Mathematical Researches, 9 (1), 164--188, 2023.

\bibitem{gjs00}
G. Gong, X. Jiang, and H. Su, \emph{Obstructions to 
\( \mathcal{Z} \)-stability for unital simple
C*-algebras}, Canad. Math. Bull. \textbf{43} (2000), 418–426.

\bibitem{gl20}
G. Gong and H. Lin, \emph{On classification of 
non-unital amenable simple C*-algebras, II}, 
J. Geom. Phys. \textbf{158} (2020), article no. 103865, 102 pp.

\bibitem{gl22}
G. Gong and H. Lin, \emph{On classification of 
non-unital amenable simple C*-algebras, III : The range and the reduction}, 
Ann. $\mathrm{K}$-theory \textbf{7} (2022), 279--384.

\bibitem{gl24}
G. Gong and H. Lin, \emph{On classification of 
non-unital amenable simple C*-algebras, IV: 
Stably projectionless algebras}, Ann. $\mathrm{K}$-theory 
\textbf{9} (2024), 143--339.

\bibitem{gln23}
G. Gong, H. Lin, and Z. Niu, \emph{Homomorphisms into 
simple \( \mathcal{Z} \)-stable C*-algebras, II},
J. Noncommut. Geom. \textbf{17} (2023), 835–898.

\bibitem{ki}
E. Kirchberg, \emph{The classification of purely infinite C*-algebras using Kasparov’s \\ theory}, manuscript available at https://ivv5hpp.uni-muenster.de/u/echters/ekneu1.pdf

\bibitem{kp00}
E. Kirshberg and N. C. Phillips, \emph{Embedding of 
exact C*-algebras in the Cuntz algebra \( \mathcal{O}_{2} \)}, 
J. reine angew. Math. \textbf{525} (2000), 17–53. 

\bibitem{la98} 
S. Mac Lane, \emph{Categories for the Working Mathematician}, 
Second edition, Springer, New York, 1998.

\bibitem{nt96}
K. E. Nielsen and K. Thomsen, \emph{Limits of circle algebras}, 
Expo. Math. \textbf{14} (1996), 17--56.

\bibitem{ph00}
N. C. Phillips, \emph{A classification theorem for 
nuclear purely infinite simple C*-algebras},
Doc. Math. \textbf{5} (2000), 49--114.

\bibitem{ro12}
M. R{\o}rdam, \emph{The stable and the real rank of \( \mathcal{Z} \)-absorbing C*-algebras},
Internat. J. Math. \textbf{15} (2012), 1065--1084.

\bibitem{tww17}
A. Tikuisis, S. White, and W. Winter, \emph{Quasidiagonality of 
nuclear C*-algebras}, Ann. of Math. \textbf{185} (2017), 
229--284.
\end{thebibliography}
\end{document}